\documentclass[reqno,11pt,oneside]{amsart}
\numberwithin{equation}{section}
\usepackage{amsthm,amssymb}
\newtheorem{Lemma}{Lemma}[section]
\newtheorem{Theorem}[Lemma]{Theorem}
\newtheorem{Corollary}[Lemma]{Corollary}
\theoremstyle{definition}
\newtheorem{Remark}[Lemma]{Remark}
\usepackage{geometry}
\usepackage{tensor}
\usepackage{enumerate}
\usepackage{tikz}
\usetikzlibrary{arrows.meta}
\newcommand{\ap}[1]{%
\tikz[baseline=-0.6ex,x=.32cm,y=.3cm,
	dot/.style={circle,fill,inner sep=0.7pt},
	>={Stealth[length=2.6pt,width=2.6pt]},
	every path/.style={line width=.4pt}]{
  \node[dot] (L) at (-2,0) {};
  \node[dot] (TL) at (-1,1) {};
  \node[dot] (BL) at (-1,-1) {};
  \node[dot] (C) at (0,0) {};
  \node[dot] (TR) at (1,1) {};
  \node[dot] (BR) at (1,-1) {};
  \node[dot] (R) at (2,0) {};
  \foreach[count=\i] \v in {#1}{
    \ifnum\i>1
      \draw[->] (\prev) -- (\v);
    \fi
    \xdef\prev{\v}
  }
}%
}
\usepackage{xcolor}
\usepackage[colorlinks,allcolors=teal]{hyperref}
\newcommand{\pa}{\partial}
\newcommand{\BC}{\mathbb{C}}
\newcommand{\BF}{\mathbb{F}}
\newcommand{\Fg}{\mathfrak{g}}
\newcommand{\Fh}{\mathfrak{h}}
\newcommand{\Fk}{\mathfrak{k}}
\newcommand{\Fn}{\mathfrak{n}}
\newcommand{\Fsl}{\mathfrak{sl}}
\newcommand{\Fgl}{\mathfrak{gl}}
\newcommand{\Fso}{\mathfrak{so}}
\newcommand{\al}{\alpha}
\newcommand{\be}{\beta}
\newcommand{\ga}{\gamma}
\newcommand{\la}{\lambda}
\newcommand{\si}{\sigma}
\newcommand{\Om}{\Omega}
\newcommand{\op}{\operatorname}
\newcommand{\act}{\triangleright}
\title[Structure Constants for Reduction Algebras]{Structure Constants for Reduction Algebras}
\author{Jonas T. Hartwig}
\address{Department of Mathematics, Iowa State University, Ames, IA-50011, USA}
\email{jth@iastate.edu}
\urladdr{jthartwig.net}
\thanks{The author was supported in part by the Army Research Office grant W911NF-24-1-0058.
The author used Claude (Anthropic) to help draft parts of the text and proofs, and to check formulas by computer. The author has verified the content and takes full responsibility for it.}
\date{}

\begin{document}
\begin{abstract}
Finding a presentation of a reduction algebra usually requires inverting large systems of linear equations over a field of rational functions, case by case. We show that these systems have a uniform solution, given by an explicit inverse formula for the diamond product on double cosets. The coefficients depend only on the quadratic Casimir. The method is based on the author's ABRR summation formulas for the extremal projector, and it gives complete presentations for a wide range of reduction algebras, associated with Lie algebras and Lie superalgebras. As examples, for the differential reduction algebra of $\mathfrak{spo}(2m|n)$, associated with its action on the Weyl--Clifford superalgebra, we find all structure constants in the presentation in closed form. As a corollary, it is a generalized Weyl algebra for $n=0$, and embeds in a twisted generalized Weyl algebra in general. We also find a complete presentation of the diagonal reduction algebra of $\mathfrak{osp}(2|2)\cong\Fsl(2|1)$.
\end{abstract}
\maketitle

\section{Introduction}\label{sec:introduction}

\subsection{Background}\label{sec:background}
Let $\Fg$ be a finite-dimensional complex Lie algebra and $\Fk=\Fn_-\oplus\Fh\oplus\Fn_+$ a subalgebra which is reductive in $\Fg$. To decompose a representation $V$ of $\Fg$ as a representation of $\Fk$, one studies the space $V^+=\{v\in V\mid\Fn_+v=0\}$ of highest weight vectors for $\Fk$. Elements of $U(\Fg)$ acting on $V^+$, called lowering and raising operators, were first constructed for the pairs $\Fgl_{n-1}\subset\Fgl_n$ and $\Fso_{n-1}\subset\Fso_n$ \cite{NagMos1965,PanHec1967,Wong1967}, see also \cite{Molev2006}. Mickelsson \cite{Mickelsson1973} put them into a general framework by introducing the \emph{step algebra} $N/U(\Fg)\Fn_+$, where $N$ is the normalizer of the left ideal $U(\Fg)\Fn_+$. It was studied further by van den Hombergh \cite{vdHombergh1975,vdHombergh1976}, who also gave generators and relations in several cases, where the algebra turns out to be a generalized Weyl algebra in the sense of Bavula \cite{Bavula1992}.

Zhelobenko \cite{Zh1983a,Zh1983b,Zh1988} observed that the situation improves if $U(\Fg)$ is replaced by its localization $U'(\Fg)$ at $U(\Fh)\setminus\{0\}$. The resulting algebra $Z(\Fg,\Fk)$ is known as a \emph{reduction algebra} or Mickelsson--Zhelobenko algebra. He related it to the extremal projector $P$ of Asherova, Smirnov and Tolstoy \cite{AST1971,Tolstoy2011}, the unique element with constant term $1$ of a certain completion of $U'(\Fk)$ satisfying
\begin{equation}
\Fn_+P=0=P\Fn_-,\qquad P^2=P.
\end{equation}
In terms of double cosets \cite{Khoroshkin2004,KhoOgi2008}, $Z(\Fg,\Fk)$ is the space $U'(\Fg)/(\Fn_-U'(\Fg)+U'(\Fg)\Fn_+)$. Let $\bar s=\overline{s}$ denote the double coset $s+\Fn_-U'(\Fg)+U'(\Fg)\Fn_+$ of $s\in U'(\Fg)$. Then the product is $\bar s\diamond\bar t=\overline{sPt}$. If $x_1,\ldots,x_r$ is a weight basis of a $\Fk$-invariant complement of $\Fk$ in $\Fg$, then $Z(\Fg,\Fk)$ is generated by $\bar x_1,\ldots,\bar x_r$ over the field of fractions $U'(\Fh)$ of $U(\Fh)$.

Complete presentations are known only in few cases: for certain pairs of classical Lie algebras \cite{Zh1983b}, for the diagonal reduction algebras of $\Fgl_n$ \cite{KhoOgi2010,KhoOgi2011,KhoOgi2017} and $\mathfrak{osp}(1|2)$ \cite{HW2022}, for the differential reduction algebras of $\Fgl_n$ \cite{KhoOgi2017,HerOgi2017,Herlemont2017} and $\mathfrak{sp}_4$ \cite{HW2025}, and for $\Fgl_n\subset\Fgl_n\ltimes S^2(\BC^n)$ \cite{Baker2026}, from which the homogeneous relations of the diagonal reduction algebra of $\mathfrak{sp}_{2n}$ are obtained. For applications to representations of Yangians see \cite{KhoNaz2006a,KhoNaz2006b,KhoNaz2012}, for superalgebras \cite{Tolstoy1986}, and for quantum groups \cite{AshMud2015,MudStu2023}.

What makes such calculations long and tedious is the following. Inserting the expansion of $P$ one obtains
\begin{equation}\label{eq:M}
\bar x_i\diamond\bar x_j=\sum_{k,l}D_{ij}^{kl}\;\overline{x_kx_l},\qquad D_{ij}^{kl}\in U'(\Fh).
\end{equation}
But the relations of $U(\Fg)$ are relations between the ordinary products $x_kx_l$. To turn them into relations in $Z(\Fg,\Fk)$ one has to invert the matrix $D$, that is, solve a system of linear equations over the function field $U'(\Fh)$ which grows with the rank of $\Fk$. The inverse exists, and its entries can be determined recursively \cite[(5.10)]{Zh1988}, but the crucial point is to know them completely and explicitly. So far this has required a separate calculation for each algebra.

The main discovery of this paper is that there is a universal solution to this problem.
Arnaudon, Buffenoir, Ragoucy and Roche \cite{ABRR} found a linear equation for the universal solution of the dynamical Yang--Baxter equation, and Khoroshkin \cite{Khoroshkin2004} realized that this solution and the extremal projector are essentially the same object. In \cite{Hartwig2026} the author used these ideas to give an explicit summation formula for $P$,\footnote{also in the more general case of relative extremal projectors, though we do not need those in this paper} using only a quadratic Casimir $\Om=\Om_0+\sum_\be f_\be e_\be$ of $\Fk$ as starting point, where $\Om_0\in U(\Fh)$ and the sum is over the positive roots. The result is
\begin{equation}\label{eq:ABRR}
P=\sum (-1)^\ell\,\psi_{\be_1}\psi_{\be_1+\be_2}\cdots\psi_{\be_1+\cdots+\be_\ell}\, f_{\be_1}\cdots f_{\be_\ell}e_{\be_\ell}\cdots e_{\be_1},\qquad
\psi_\la=\frac{1}{\Om_0^\la-\Om_0},
\end{equation}
where the sum is over all finite sequences of positive roots, and $\varphi\mapsto\varphi^\la$ is the automorphism of $U'(\Fh)$ with $h^\la=h+\la(h)$ for $h\in\Fh$. We show that the inverse of $D$ is given by a sum of the same kind.

\subsection{Main results}\label{sec:main}
From now on we work over a field $\BF$ of characteristic zero, and $\Fg=\Fn_-\oplus\Fh\oplus\Fn_+$ denotes the Lie superalgebra with respect to which we reduce, so it plays the role of $\Fk$ above. It can be any Lie superalgebra, not necessarily finite-dimensional, satisfying the assumptions in Section \ref{sec:setting}, for example a finite-dimensional split reductive Lie algebra, $\Fgl(m|n)$, $\mathfrak{spo}(2m|n)$, or a direct sum of such.
All brackets are super brackets, and $|x|\in\{0,1\}$ is the parity of $x$. Let $\{e_i\}$ be a weight basis of $\Fn_+$, let $\be_i\in\Fh^\ast$ be the weight of $e_i$, and let $\{f^i\}$ be the basis of $\Fn_-$ such that the quadratic Casimir is $\Om=\Om_0+\sum_if^ie_i$ with $\Om_0\in U(\Fh)$. For the weight $\la\neq0$ of a nonzero element of $U(\Fn_+)$, and for a sequence $(\ga_1,\ldots,\ga_\ell)$ of positive roots for which all factors below are defined, put
\begin{equation}\label{eq:F-tails}
\varphi_\la=\psi_\la^{-\la}=\frac{1}{\Om_0-\Om_0^{-\la}},\qquad
\Phi(\ga_1,\ldots,\ga_\ell)=\varphi_{\ga_1+\cdots+\ga_\ell}\,\varphi_{\ga_2+\cdots+\ga_\ell}\cdots\varphi_{\ga_\ell}.
\end{equation}

Let $B$ be an associative superalgebra on which $\Fg$ acts by superderivations, denoted $x\act t$ for $x\in\Fg$, $t\in B$. We assume that $B$ has a homogeneous basis $\{t_a\}$ of weight vectors, containing $1$, and that
\begin{equation}\label{eq:finite}
\dim U(\Fn_+)\act t<\infty\qquad\text{for all $t\in B$.}
\end{equation}
In the smash product $B\rtimes U(\Fg)$ we have $[x,t]=x\act t$. Let $A$ be the Ore localization
\begin{equation}\label{eq:A}
A=(U(\Fh)\setminus\{0\})^{-1}\bigl(B\rtimes U(\Fg)\bigr).
\end{equation}
For $s\in A$ let $\bar s=\overline{s}$ denote the double coset $s+\Fn_-A+A\Fn_+$. The \emph{reduction algebra} $Z_B$ is the space of double cosets with the diamond product:
\begin{equation}\label{eq:ZB}
Z_B=A/(\Fn_-A+A\Fn_+),\qquad \bar s\diamond\bar t=\overline{sPt}.
\end{equation}
If $N$ is the normalizer of the left ideal $A\Fn_+$ in $A$, then $s+A\Fn_+\mapsto\bar s$ is an isomorphism $N/A\Fn_+\cong Z_B$, see \cite{KhoOgi2008}, \cite[Section 2]{HW2022}. In particular, $Z_B$ is associative.

If $t\in B$ has weight $\mu$ then $\bar t\,h=(h-\mu(h))\,\bar t$ for $h\in\Fh$. We call these the weight relations. They are always understood when we give a presentation of $Z_B$ over $U'(\Fh)$. If $\Fg$ is finite-dimensional and $B=U(\Fg)$ with the adjoint action, then $Z_B$ is the diagonal reduction algebra of $\Fg$, and if $B$ is a Weyl (super)algebra it is a differential reduction algebra. The reduction algebra associated to a homomorphism $U(\Fg)\to B$, such as $Z(\Fg',\Fg)$ for a pair $\Fg\subset\Fg'$ as in Section \ref{sec:background}, is an explicit quotient of $Z_B$, see Corollary \ref{cor:quotient}.

\begin{Theorem}[Inverse formula]\label{thm:inverse}
For all $s,t\in B$, the following holds in $Z_B$:
\begin{equation}\label{eq:inverse-bracket}
\overline{st}=\sum\,\overline{[\cdots[[s,f^{i_1}],f^{i_2}],\cdots,f^{i_\ell}]}\;\Phi(\be_{i_1},\ldots,\be_{i_\ell})\diamond\overline{[e_{i_\ell},\cdots,[e_{i_2},[e_{i_1},t]]\cdots]}
\end{equation}
where the sum is over all finite sequences $(i_1,\ldots,i_\ell)$, $\ell\ge0$, with $e_{i_\ell}\cdots e_{i_1}\neq0$ in $U(\Fg)$. Only finitely many terms are nonzero.
\end{Theorem}

Write the multiplication of $B$ and the action of $\Fg$ as
\begin{equation}\label{eq:f-tensors}
t_at_b=\tensor{f}{_a_b^c}t_c,\qquad e_i\act t_a=\tensor{f}{_i_a^b}t_b,\qquad f^i\act t_a=\tensor{f}{^i_a^b}t_b,
\end{equation}
with summation over repeated indices, and let $\mu_a$ be the weight of $t_a$. For a sequence $(i_1,\ldots,i_\ell)$ as in Theorem \ref{thm:inverse} let $\tau_k=\be_{i_k}+\cdots+\be_{i_\ell}$ and define, summing over $a_1,\ldots,a_{\ell-1}$ and $b_1,\ldots,b_{\ell-1}$, with $a_0=a$, $a_\ell=c$, $b_0=b$, $b_\ell=d$,
\begin{equation}\label{eq:S}
\tensor{S}{_a_b^c^d}=\sum_{\ell\ge0}(-1)^\ell\ \sum_{i_1,\ldots,i_\ell}\ \prod_{k=1}^{\ell}\Bigl((-1)^{|i_k||a_{k-1}|}\;\varphi_{\tau_k}^{\,\tau_1-\mu_a}\;\tensor{f}{^{i_k}_{a_{k-1}}^{a_k}}\;\tensor{f}{_{i_k}_{b_{k-1}}^{b_k}}\Bigr)\in U'(\Fh).
\end{equation}

\begin{Theorem}\label{thm:table}
We have $\tensor{f}{_a_b^c}\,\bar t_c=\tensor{S}{_a_b^c^d}\;\bar t_c\diamond\bar t_d$ in $Z_B$. The matrix $S$ is unitriangular with respect to the weight of the first index, and the structure constants of $Z_B$ in the left $U'(\Fh)$-basis $\{\bar t_a\}$ are given by
\begin{equation}
\bar t_a\diamond\bar t_b=\tensor{(S^{-1})}{_a_b^c^d}\;\tensor{f}{_c_d^e}\;\bar t_e .
\end{equation}
\end{Theorem}

\begin{Theorem}\label{thm:presentation}
Let $V$ be a $\Fg$-module with weight basis $\{v_a\}$ such that $U(\Fn_+)\act v$ is finite-dimensional for every $v\in V$. Let $B=T(V)/(R)$ where $R\subset T(V)$ is a $\Fg$-submodule spanned by
\begin{equation}
c_r^{ab}v_av_b+c_r^av_a+c_r
\end{equation}
for some $c_r^{ab},c_r^a,c_r\in\BF$ ($r$ in some index set). Then a complete set of relations for $Z_B$ is
\begin{equation}\label{eq:quad}
c_r^{ab}\,\tensor{S}{_a_b^c^d}\;\bar v_c\diamond\bar v_d+c_r^a\,\bar v_a+c_r=0 ,
\end{equation}
where $\tensor{S}{_a_b^c^d}$ is given by \eqref{eq:S} in terms of the action of $\Fg$ on $V$.
\end{Theorem}

These theorems are proved in Section \ref{sec:reduction}. In Section \ref{sec:differential} we evaluate \eqref{eq:quad} in closed form for $\Fg=\mathfrak{spo}(2m|n)$ acting on the Weyl--Clifford superalgebra $W(2m|n)$ (Theorem \ref{thm:spo}), and show that $Z_W$ is a generalized Weyl algebra for $n=0$ and embeds in a twisted generalized Weyl algebra in general (Corollary \ref{cor:TGWA}). This solves a conjecture from \cite{HW2025} in the affirmative. As another application, in Section \ref{sec:diagonal} we find a complete presentation of the diagonal reduction algebra of $\mathfrak{osp}(2|2)$ (Theorem \ref{thm:osp22}).

\section{Proofs of the main results}\label{sec:reduction}

\subsection{Assumptions and notation}\label{sec:setting}
We assume that $\Fg$ satisfies the assumptions of \cite[Section 2]{Hartwig2026}. That is, $\Fh$ is even and maximal abelian, $\Fn_\pm$ have bases of weight vectors, and there is a (generalized) quadratic Casimir $\Om=\Om_0+\sum_if^ie_i$, which is well-defined as an operator on $U(\Fg)/U(\Fg)\Fn_+$ and commutes with $U(\Fg)$. Moreover, any element of $U(\Fg)$ commuting with $\Om_0$ commutes with $\Fh$. We also assume that $\Fh$ and the weight spaces of $U(\Fn_\pm)$ are finite-dimensional, and that no nonempty sum of the weights $\be_i$ is zero. Besides the examples mentioned above, this includes contragredient Lie superalgebras whose Cartan matrix is symmetrizable and admissible, see \cite[Section 7]{Hartwig2026}, \cite{Serganova2010}, \cite{Rao2021}.

Let $Q_+$ be the set of all finite sums of the weights $\be_i$, and write $\la\succ0$ if $\la\in Q_+\setminus\{0\}$. If $x$ has weight $\mu$ and $\varphi\in U'(\Fh)$, then
\begin{equation}\label{eq:shift}
x\varphi=\varphi^{-\mu}x .
\end{equation}
A nonzero $x\in U(\Fn_+)$ of weight $\la\succ0$ does not commute with $\Fh$, hence not with $\Om_0$. So $\Om_0^\la\neq\Om_0$, and $\psi_\la$ and $\varphi_\la$ are well-defined.

If $\Fg$ is finite-dimensional with nondegenerate invariant form $(\cdot,\cdot)$, let $\rho$ be half the sum of the even positive roots minus half the sum of the odd positive roots, and let $\Om$ be half of the usual Casimir. Then
\begin{equation}\label{eq:psi-reductive}
\varphi_\la=\frac{1}{h_\la+(\rho,\la)-\frac{1}{2}(\la,\la)},
\end{equation}
where $h_\la\in\Fh$ is defined by $(h_\la,h)=\la(h)$ for $h\in\Fh$.

\subsection{The inverse formula}
Let $M=U'(\Fg)/U'(\Fg)\Fn_+$ be the localized universal Verma module, and let $1_M$ be the coset of $1$. Then $M=\bigoplus_{\la\in Q_+}M_{-\la}$ with $M_0=U'(\Fh)1_M$, and $P$ acts as the projection onto $M_0$ along the other weight spaces.

\begin{Lemma}\label{lem:key}
As operators on $M$,
\begin{equation}\label{eq:key}
\sum_{\ell\ge0}\ \sum_{i_1,\ldots,i_\ell}f^{i_1}\cdots f^{i_\ell}\,\Phi(\be_{i_1},\ldots,\be_{i_\ell})\,P\,e_{i_\ell}\cdots e_{i_1}=1 ,
\end{equation}
where the sum is over the same sequences as in Theorem \ref{thm:inverse}.
\end{Lemma}
\begin{proof}
On $M_0$ only the term $\ell=0$ is nonzero, and it is the identity. Let $v\in M_{-\la}$ with $\la\succ0$, and write $v=u1_M$ with $u$ of weight $-\la$. Since $\Om$ commutes with $u$ and $\Fn_+1_M=0$, we have $\Om v=u\Om_01_M=\Om_0^\la v$. So $v=\psi_\la\sum_if^ie_iv$, as in \cite[Lemma 3.1]{Hartwig2026}. By \eqref{eq:shift} this can be written as
\begin{equation}
v=\sum_if^i\,\psi_\la^{-\be_i}\,e_iv .
\end{equation}
We iterate this until we reach $M_0$. In a term $f^{i_1}\cdots f^{i_\ell}\,\cdot\,e_{i_\ell}\cdots e_{i_1}v$ with $\be_{i_1}+\cdots+\be_{i_\ell}=\la$ the $k$th factor $\psi_{\tau_k}$, $\tau_k=\be_{i_k}+\cdots+\be_{i_\ell}$, is moved to the right past $f^{i_k}\cdots f^{i_\ell}$ and becomes $\psi_{\tau_k}^{-\tau_k}=\varphi_{\tau_k}$. This gives the coefficient $\Phi(\be_{i_1},\ldots,\be_{i_\ell})$. On $M_{-\la}$ the operator $Pe_{i_\ell}\cdots e_{i_1}$ is $e_{i_\ell}\cdots e_{i_1}$ if the weights add up to $\la$, and zero otherwise.
\end{proof}

By \eqref{eq:finite} there are, for each $t\in B$, only finitely many sequences with $e_{i_\ell}\cdots e_{i_1}\act t\neq0$. Since $et\equiv e\act t$ modulo $A\Fn_+$ for $e\in\Fn_+$, a series with terms in $U(\Fn_-)U'(\Fh)U(\Fn_+)$ can therefore be applied to the coset of $t$ in $A/A\Fn_+$. In particular $sPt$ makes sense modulo $A\Fn_+$.

\begin{Lemma}\label{lem:transfer}
If two such series agree on $M$, then they agree on the coset of $t$ in $A/A\Fn_+$ for every $t\in B$.
\end{Lemma}
\begin{proof}
By the proof of Lemma \ref{lem:key}, no nonzero element of $M_{-\mu}$, $\mu\succ0$, is annihilated by $U(\Fn_+)_\mu$. Since $U(\Fn_+)_\mu$ and $U(\Fn_-)_{-\mu}$ have the same finite dimension, the pairing $U(\Fn_+)_\mu\times M_{-\mu}\to M_0$ is nondegenerate. If a series is nonzero, let $\mu$ be minimal such that its component in $U(\Fn_-)U'(\Fh)U(\Fn_+)_\mu$ is nonzero. Then it acts by a nonzero operator on $M_{-\mu}$.
\end{proof}

\begin{proof}[Proof of Theorem \ref{thm:inverse}]
By Lemma \ref{lem:transfer} we may apply \eqref{eq:key} to the coset of $t$. Multiplying by $s$ we get
\begin{equation}
st\equiv\sum s\,f^{i_1}\cdots f^{i_\ell}\,\Phi(\be_{i_1},\ldots,\be_{i_\ell})\,P\,e_{i_\ell}\cdots e_{i_1}\,t\pmod{A\Fn_+}.
\end{equation}
For $f\in\Fn_-$ we have $sf\equiv[s,f]$ modulo $\Fn_-A$. So first $f^{i_1}$ is absorbed into $s$, then $f^{i_2}$, and so on. Similarly $e_{i_1}$ is absorbed into $t$ modulo $A\Fn_+$, then $e_{i_2}$, and so on.
\end{proof}

\begin{Lemma}[{cf.~\cite[Proposition 3.2]{Hartwig2025}}]\label{lem:size}
The map $U'(\Fh)\otimes B\to Z_B$, $\varphi\otimes t\mapsto\overline{\varphi t}$, is bijective.
\end{Lemma}
\begin{proof}
Multiplication $U(\Fn_-)\otimes(U'(\Fh)\otimes B)\otimes U(\Fn_+)\to A$ is bijective by the PBW theorem, and $\Fn_-A+A\Fn_+$ is the span of the images of the terms with a factor in $\Fn_-U(\Fn_-)$ or $U(\Fn_+)\Fn_+$.
\end{proof}

\begin{proof}[Proof of Theorem \ref{thm:table}]
The first formula is \eqref{eq:inverse-bracket} for $s=t_a$, $t=t_b$. We have $[s,f]=-(-1)^{|s||f|}f\act s$, and moving $\Phi(\be_{i_1},\ldots,\be_{i_\ell})=\prod_k\varphi_{\tau_k}$ to the left past a vector of weight $\mu_a-\tau_1$ shifts it by $\tau_1-\mu_a$. The term $\ell=0$ in \eqref{eq:S} is $\delta_a^c\delta_b^d$, and the others have $\mu_a-\mu_c=\mu_d-\mu_b\succ0$. The matrix $S-1$ represents an operator that replaces $t_b$ by elements of $U(\Fn_+)\act t_b$ of higher weight. So it is locally nilpotent by \eqref{eq:finite}, and $S$ is invertible.
\end{proof}

\subsection{Presentations}
\begin{proof}[Proof of Theorem \ref{thm:presentation}]
The algebras $T=T(V)$ and $B$ satisfy \eqref{eq:finite}, since $U(\Fn_+)\act(tt')\subset(U(\Fn_+)\act t)(U(\Fn_+)\act t')$.

\emph{Step 1: $R=0$.} We show that $Z_T$ is freely generated by the $\bar v_a$, up to the weight relations. By induction on the degree $n$ it suffices that the map
\begin{equation}
m:U'(\Fh)\otimes V\otimes V^{\otimes(n-1)}\to\overline{U'(\Fh)V^{\otimes n}},\qquad \varphi\otimes v\otimes t\mapsto\varphi\,\bar v\diamond\bar t
\end{equation}
is bijective. Let $\Theta$ be the left $U'(\Fh)$-linear endomorphism that sends $v\otimes t$ to the right side of \eqref{eq:inverse-bracket} for $s=v$, with coefficients moved to the left and $\diamond$ replaced by $\otimes$. Then $m(\Theta(v\otimes t))=\overline{vt}$, so $m\circ\Theta$ is bijective by Lemma \ref{lem:size}. Moreover $\Theta-1$ replaces $t$ by elements of $U(\Fn_+)\act t$ of higher weight, so it is locally nilpotent by \eqref{eq:finite}. Hence $\Theta$ and $m$ are bijective.

\emph{Step 2.} Let $J=TRT$. By Lemma \ref{lem:size} the kernel of $Z_T\to Z_B$ is $\overline{U'(\Fh)J}$. We show that it is generated by $\bar R$. For $t,t'\in T$ and $r\in R$ the inverse formula expresses $\overline{t\cdot rt'}$ as a sum of terms $\overline{t''}\,\Phi\diamond\bar u$ with $u\in U(\Fn_+)\act(RT)\subset RT$, because $R$ is $\Fg$-stable. In the same way each $\bar u$ is a sum of terms $\overline{r'}\,\Phi\diamond\overline{t'''}$ with $r'\in U(\Fn_-)\act R\subset R$. So $\overline{trt'}$ lies in the ideal generated by $\bar R$. By Theorem \ref{thm:table} the relations $\bar r=0$ are \eqref{eq:quad}.
\end{proof}

For reductive pairs of Lie algebras the following PBW property goes back to \cite[Theorem 4]{Zh1983a}, see also \cite{Zh1988,KhoOgi2010,KhoOgi2014}.

\begin{Corollary}\label{cor:ordering}
In the situation of Theorem \ref{thm:presentation}, suppose that $R$ is spanned by elements
\begin{equation}
v_bv_a-(-1)^{|a||b|}v_av_b-l_{ba},\qquad l_{ba}\in V\oplus\BF,
\end{equation}
that $\op{gr}B$ is the supersymmetric algebra of $V$, and that the weight spaces of $V^{\otimes n}$ are finite-dimensional. Order the basis of $V$ so that $a<b$ whenever $\mu_b-\mu_a\succ0$. Then the ordered monomials
\begin{equation}
\bar v_{a_1}\diamond\cdots\diamond\bar v_{a_n},\qquad a_1\le\cdots\le a_n,\quad a_k<a_{k+1}\text{ if $v_{a_k}$ is odd},
\end{equation}
form a left $U'(\Fh)$-basis of $Z_B$. Any product of generators is brought to ordered form in finitely many steps, by using \eqref{eq:quad} repeatedly to replace $\bar v_b\diamond\bar v_a$ for $a<b$, and for $a=b$ if $v_a$ is odd.
\end{Corollary}
\begin{proof}
If $\tensor{S}{_a_b^c^d}\neq0$ and $(c,d)\neq(a,b)$, then $\mu_a-\mu_c\succ0$, so $c<a$. Hence each replacement gives lexicographically smaller monomials of the same length, and shorter ones. The weight does not change, and there are finitely many monomials of given weight and bounded length, so the process stops. This shows that the ordered monomials of length at most $n$ span the image in $Z_B$ of the elements of degree at most $n$. By Lemma \ref{lem:size} and the assumption on $\op{gr}B$, in each weight there are as many of them as the dimension over $U'(\Fh)$. So they are linearly independent.
\end{proof}

Let $\omega:U(\Fg)\to B$ be a homomorphism which is injective on $U(\Fh)$, and let $\Fg$ act on $B$ by $x\act t=[\omega(x),t]$. The reduction algebra associated to $\omega$ is $B'/(\omega(\Fn_-)B'+B'\omega(\Fn_+))$ with the diamond product, where $B'$ is the localization of $B$ at $\omega(U(\Fh)\setminus\{0\})$.

\begin{Corollary}\label{cor:quotient}
If $\Fg$ is finite-dimensional, then the reduction algebra associated to $\omega$ is the quotient of $Z_B$ by the relations $\overline{\omega(x)}=0$ for $x\in\Fn_\pm$ and $\overline{\omega(h)}=h$ for $h\in\Fh$.
\end{Corollary}
\begin{proof}
The homomorphism $A\to B'$ given by $t\mapsto t$ for $t\in B$ and $x\mapsto\omega(x)$ for $x\in\Fg$ is surjective, and its kernel is the ideal generated by $R'=\{x-\omega(x)\mid x\in\Fg\}$. The elements of $R'$ commute with $B$, and $R'\cong\Fg$ as a $\Fg$-module. So the image of this ideal in $Z_B$ is spanned over $U'(\Fh)$ by the elements $\overline{tr}$ with $t\in B$, $r\in R'$. For a weight vector $r$, expanding $P$ gives $\bar t\diamond\bar r\in\overline{tr}+\sum U'(\Fh)\,\overline{t'r'}$ with $t'\in B$ and $r'\in R'$ of higher weight. By induction on the weight, $\overline{tr}$ is in the ideal of $Z_B$ generated by $\overline{R'}$.
\end{proof}

For example, for a pair $\Fg\subset\Fg'$ as in Section \ref{sec:background} we take $B=U(\Fg')$. Then Theorem \ref{thm:presentation} with $V=\Fg'$ and Corollary \ref{cor:quotient} give a complete presentation of $Z(\Fg',\Fg)$.

\section{Differential reduction algebras}\label{sec:differential}

\subsection{Presentation}
Let $p\ge1$ and $I=\{\pm1,\ldots,\pm p\}$ or $I=\{0,\pm1,\ldots,\pm p\}$. Let $V=\BF^{2m|n}$ with homogeneous basis $\{v_a\}_{a\in I}$, where $v_a$ and $v_{-a}$ have the same parity $|a|$, and $v_0$ is odd. So $n$ is even in the first case and odd in the second. Put $s_a=(-1)^{|a|}$. In particular $s_0=-1$, and $m$ of the signs $s_1,\ldots,s_p$ are equal to $1$. The \emph{Weyl--Clifford superalgebra} $W=W(2m|n)$ is generated by $V$ with relations
\begin{equation}\label{eq:W}
v_{-a}v_a-s_a\,v_av_{-a}=1\quad(a\ge0),\qquad v_av_b=(-1)^{|a||b|}v_bv_a\quad(a\neq-b).
\end{equation}
So $v_{-a}$ and $v_a$, $a>0$, are $\pa$ and $x$ if $s_a=1$, and generators of a Clifford algebra if $s_a=-1$. The elements $v_av_b+(-1)^{|a||b|}v_bv_a$ span a copy of $\Fg=\mathfrak{spo}(2m|n)$ in $W$, which acts on $W$ by super commutators, and $V$ is the natural representation. This is $\mathfrak{osp}(n|2m)$ with the parity of the natural representation reversed. We determine the reduction algebra $Z_W$ of $W\rtimes U(\Fg)$.

Let $\nu_a$ be the weight of $v_a$, so $\nu_{-a}=-\nu_a$, and let $h_1,\ldots,h_p$ be the basis of $\Fh$ with $\nu_i(h_j)=\delta_{ij}$. We take the positive system in which the positive roots are of the form $\nu_a-\nu_b$ with $a>b$. We normalize the form by $(\nu_i,\nu_j)=s_i\delta_{ij}$, and let $\Om$ be half of the Casimir. Define $z_a\in U(\Fh)$, $a\in I$, by $z_0=0$ and
\begin{equation}\label{eq:z}
z_i=s_ih_i+s_1+s_2+\cdots+s_i+\begin{cases}\frac12,&\text{$n$ even},\\0,&\text{$n$ odd},\end{cases}\qquad z_{-i}=s_i-z_i,\qquad 1\le i\le p.
\end{equation}
Equivalently, $z_a=h_{\nu_a}+(\rho,\nu_a)+\frac12(\nu_a,\nu_a)$. For $1\le i,j\le p$ put $C_0=-\frac12$ and
\begin{align}
C_i&=s_i\prod_{k=1}^{i-1}\Bigl(1+\frac{s_k}{z_{-i}-z_{-k}}\Bigr)\cdot\begin{cases}1,&\text{$n$ even},\\1-\frac{1}{2z_{-i}},&\text{$n$ odd},\end{cases}\label{eq:C}\\
D_j&=\prod_{k=1}^{j-1}\Bigl(1+\frac{s_k}{z_j-z_k}\Bigr)\cdot\begin{cases}2z_j+1,&\text{$n$ even},\\2z_j,&\text{$n$ odd}.\end{cases}\label{eq:D}
\end{align}

\begin{Theorem}\label{thm:spo}
The differential reduction algebra $Z_W$ of $\mathfrak{spo}(2m|n)$ is presented over $U'(\Fh)$ by the generators $\bar v_a$, $a\in I$, the weight relations, and
\begin{align}
\bar v_a\diamond\bar v_b&=(-1)^{|a||b|}\Bigl(1+\frac{1}{z_{-b}-z_{-a}}\Bigr)\bar v_b\diamond\bar v_a,& &a>b,\ a\neq-b,\label{eq:spo1}\\
\bar v_a\diamond\bar v_a&=0,& &a\neq0,\ s_a=-1,\label{eq:spo2}\\
\bar v_i\diamond\bar v_{-i}&=-C_i+C_i\sum_{j=1}^p\frac{s_jD_j}{z_j^2-z_{-i}^2}\;\bar v_{-j}\diamond\bar v_j,& &0\le i\le p,\ i\in I.\label{eq:spo3}
\end{align}
\end{Theorem}

The first step of the proof is to evaluate the tensor $S$. Put
\begin{equation}
\begin{aligned}
u_a&=s_a\,\overline{v_{-a}v_a},& w_a&=s_a\,\bar v_{-a}\diamond\bar v_a& &(a\ge0),\\
u_{-a}&=-\overline{v_av_{-a}},& w_{-a}&=-\bar v_a\diamond\bar v_{-a}& &(a>0),
\end{aligned}
\end{equation}
and let $u$ and $w$ be the column vectors with these entries.

\begin{Lemma}\label{lem:spoS}
{\rm (a)} If $a\neq-b$, then $\overline{v_av_b}=\bar v_a\diamond\bar v_b$ for $a\le b$, and for $a>b$
\begin{equation}
\overline{v_av_b}=\bar v_a\diamond\bar v_b-\frac{(-1)^{|a||b|}}{z_{-b}-z_{-a}}\,\bar v_b\diamond\bar v_a .
\end{equation}
{\rm (b)} $u=Tw$, where $T=(T_{ab})_{a,b\in I}$ is upper unitriangular and satisfies $(Z+N)T=TZ$. Here $Z$ is the diagonal matrix with entries $z_a$, and $N_{ab}=s_a+\delta_{a,-b}$ if $a<b$, and $N_{ab}=0$ otherwise.
\end{Lemma}
\begin{proof}
Let $\{x_A\}$, $\{x^A\}$ be dual bases of $\Fg$. The operator $v\otimes v'\mapsto\sum_A[v,x^A]\otimes[x_A,v']$ on $V\otimes V$ is $K-P_V$, where $P_V(v_a\otimes v_b)=(-1)^{|a||b|}v_b\otimes v_a$, and $K$ is the $\Fg$-invariant map which sends $u_a$ to $s_a\sum_bu_b$, and $v_a\otimes v_b$ to zero if $a\neq-b$. Here $u_a$ denotes the corresponding element of $V\otimes V$, so $P_Vu_a=-u_{-a}$. The part of this operator that raises the weight of the second factor is $\sum_i[\,\cdot\,,f^i]\otimes[e_i,\,\cdot\,]$. So this maps $v_a\otimes v_b$ to $-(-1)^{|a||b|}v_b\otimes v_a$ if $a>b$, $a\neq-b$, and to zero if $a\le b$, $a\neq-b$, and it maps $u_a$ to $\sum_bN_{ab}u_b$.

By Theorem \ref{thm:inverse} and $\Phi(\ga_1,\ldots,\ga_\ell)=\varphi_{\ga_1+\cdots+\ga_\ell}\Phi(\ga_2,\ldots,\ga_\ell)$ this gives (a) with the coefficient $\varphi_{\nu_a-\nu_b}$ in the middle, and it gives $u=Tw$ with $T_{bd}=\varphi_{\nu_d-\nu_b}\sum_cN_{bc}T_{cd}$ for $b<d$, before the coefficients are moved to the left. This shifts all entries of the $d$th column by $\nu_d$. By \eqref{eq:psi-reductive}, with $\la=\nu_d-\nu_b$,
\begin{equation}
(\varphi_\la^{\,\nu_d})^{-1}=h_\la+(\rho,\la)+(\nu_d,\la)-\tfrac12(\la,\la)=h_\la+(\rho,\la)+\tfrac12(\nu_d,\nu_d)-\tfrac12(\nu_b,\nu_b)=z_d-z_b .
\end{equation}
So $(z_d-z_b)T_{bd}=(NT)_{bd}$, which is (b). The same calculation gives $(\varphi_{\nu_a-\nu_b}^{-\nu_b})^{-1}=z_{-b}-z_{-a}$ in (a).
\end{proof}

\begin{proof}[Proof of Theorem \ref{thm:spo}]
By Theorem \ref{thm:presentation} a complete set of relations is obtained by inserting Lemma \ref{lem:spoS} into \eqref{eq:W}. For $a\neq-b$ this gives \eqref{eq:spo1} and \eqref{eq:spo2}. The remaining relations are $u_a+u_{-a}=s_a$ for $a\ge0$. We have to solve them for the $w_{-i}$.

\emph{Step 1: Cauchy form.} Let $J$ be the matrix with entries $\delta_{a,-b}$, let $s$ be the column vector with entries $s_a$, and let $\mathbf 1$ be the row vector with all entries $1$. Put $X=Z+N$, so $XT=TZ$. Since $z_a+z_{-a}=s_a$ for $a\neq0$, we have
\begin{equation}\label{eq:XJ}
X+JXJ=s\mathbf 1+J .
\end{equation}
Call a row vector $r$ symmetric if $rJ=r$, and antisymmetric if $rJ=-r$. If $r$ is antisymmetric then $rs=0$, and \eqref{eq:XJ} shows that $r(X+\frac12)$ is symmetric. If $r$ is symmetric, \eqref{eq:XJ} shows that $r(X-\frac12)-\frac12(rs)\mathbf 1$ is antisymmetric. Hence
\begin{equation}\label{eq:sym}
r\ \text{symmetric}\quad\Longrightarrow\quad r\bigl(X^2-\tfrac14\bigr)-\tfrac12(rs)\,\mathbf 1\bigl(X+\tfrac12\bigr)\ \text{symmetric}.
\end{equation}
The relations say that $ru=\frac12rs$ for all symmetric $r$. Since $T$ is unitriangular there are unique symmetric $r_i$, $0\le i\le p$, $i\in I$, such that $(r_iT)_{-k}=\delta_{ik}$ for $k\ge0$. Put $F_{ij}=-(r_iT)_j$ for $j\ge1$ and $C_i=\frac12r_is$. Then the relations are equivalent to
\begin{equation}\label{eq:wF}
w_{-i}=C_i+\sum_{j=1}^pF_{ij}w_j .
\end{equation}
Let $\kappa=\mathbf 1T$. Apply \eqref{eq:sym} to $r_i$ and multiply by $T$ from the right. The result $r_iT(Z^2-\frac14)-C_i\kappa(Z+\frac12)$ is a linear combination of the $r_kT$, with coefficients given by its entries in the positions $-k\le0$. Comparing the entries in position $j\ge1$ we get
\begin{equation}\label{eq:cauchy}
F_{ij}=-\frac{C_iD_j}{z_j^2-z_{-i}^2},\qquad D_j=\kappa_j\bigl(z_j+\tfrac12\bigr)+\sum_{k\ge0}\kappa_{-k}\bigl(z_{-k}+\tfrac12\bigr)F_{kj}.
\end{equation}
With \eqref{eq:wF} this is \eqref{eq:spo3}. It remains to show that $C_i$ and $D_j$ are given by \eqref{eq:C} and \eqref{eq:D}.

\emph{Step 2: $D_j$.} Let $\pi_j=\prod_{1<k<j}\bigl(1+\frac{s_k}{z_j-z_k}\bigr)$. If $n$ is even, then $r_1=e_1+e_{-1}$, where $e_a$ are the unit row vectors. So $C_1=s_1$ and $-F_{1j}=T_{1j}+T_{-1,j}$. For $j>1$, Lemma \ref{lem:spoS}(b) gives $\sum_{a>1}T_{aj}=\pi_j$, and then
\begin{equation}
T_{1j}=\frac{s_1\pi_j}{z_j-z_1},\qquad T_{-1,j}=\frac{s_1(\pi_j+T_{1j})+T_{1j}}{z_j-z_{-1}},\qquad -F_{1j}=\frac{s_1\pi_j(2z_j+1)}{(z_j-z_1)(z_j-z_{-1})},
\end{equation}
where we used $z_1+z_{-1}=s_1$. Comparing with \eqref{eq:cauchy} we get $D_j=(2z_j+1)\pi_j\frac{z_j+z_{-1}}{z_j-z_1}$, which is \eqref{eq:D}. For $j=1$ we have $T_{11}=1$, $T_{-1,1}=\frac{s_1+1}{z_1-z_{-1}}$, and get $D_1=2z_1+1$. If $n$ is odd, then $r_0=e_0$, so $C_0=\frac12s_0=-\frac12$, and $-F_{0j}=T_{0j}=-\frac1{z_j}\prod_{0<k<j}\bigl(1+\frac{s_k}{z_j-z_k}\bigr)$. Again \eqref{eq:D} follows from \eqref{eq:cauchy}.

\emph{Step 3: $C_i$.} For $k\ge0$, Lemma \ref{lem:spoS}(b) gives $\kappa_{-k}=\prod_{l>k}\bigl(1+\frac{s_l}{z_{-k}-z_{-l}}\bigr)$. Since $\mathbf 1$ is symmetric, $\mathbf 1=\sum_k\kappa_{-k}r_k$, and therefore $\kappa_j=-\sum_k\kappa_{-k}F_{kj}$. Inserting this and the formula for $F_{kj}$ into the formula for $D_j$ in \eqref{eq:cauchy}, and dividing by $D_j$, we get
\begin{equation}\label{eq:lagrange}
\sum_{k\ge0}\frac{\kappa_{-k}C_k}{z_j+z_{-k}}=1,\qquad 1\le j\le p .
\end{equation}
Since $C_0$ is known, this determines the other $C_k$, because the Cauchy matrix $\bigl(\frac{1}{z_j+z_{-k}}\bigr)_{j,k\ge1}$ is invertible. To solve \eqref{eq:lagrange}, expand
\begin{equation}
g(x)\prod_{k=1}^p\frac{x-z_k}{x+z_{-k}}=1-\sum_{k\ge0}\frac{c_k}{x+z_{-k}},\qquad g(x)=\begin{cases}1,&\text{$n$ even},\\1+\frac{1}{2x},&\text{$n$ odd},\end{cases}
\end{equation}
in partial fractions. The left side vanishes at $x=z_j$. Using $z_k=s_k-z_{-k}$, the residues at $x=-z_{-i}$ and, for $n$ odd, at $x=0$ are
\begin{equation}
-c_i=-s_i\,g(-z_{-i})\prod_{k\neq i}\Bigl(1+\frac{s_k}{z_{-i}-z_{-k}}\Bigr),\qquad -c_0=\frac12\prod_{k=1}^p\frac{-z_k}{z_{-k}}=\tfrac12\kappa_0=-\kappa_0C_0 .
\end{equation}
So $c_k=\kappa_{-k}C_k$ for all $k\geq 0$ if $C_i$ is given by \eqref{eq:C}.
\end{proof}

\begin{Remark}\label{rem:spo}
For $(m,n)=(2,0)$ Theorem \ref{thm:spo} is the presentation for $\mathfrak{sp}_4$ in \cite[Section 3]{HW2025}, except that the coefficient $f_{12}$ in \cite[(3.8)]{HW2025} should be $-\frac{2(d+1)}{ac}$, in the notation used there.
\end{Remark}

\subsection{Generalized Weyl algebras}
The generators $\bar v_a$ and $\bar v_b$, $a\neq-b$, commute only up to the factors in \eqref{eq:spo1}. However, these factors can be removed by rescaling the generators, and then the relations \eqref{eq:spo3} take a simple form.

We recall the \emph{twisted generalized Weyl algebras} $\mathcal A_\mu(R,\si,t)$ of Mazorchuk and Turowska \cite{MazTur1999,MazTur2002}. Here $R$ is a commutative ring with commuting automorphisms $\si_i$ and elements $t_i$, and $\mu_{ij}$, $i\neq j$, are nonzero scalars. The algebra is generated over $R$ by $X_i,Y_i$ with relations
\begin{equation}\label{eq:TGWA}
\begin{gathered}
X_ir=\si_i(r)X_i,\qquad Y_ir=\si_i^{-1}(r)Y_i\qquad(r\in R),\\
Y_iX_i=t_i,\qquad X_iY_i=\si_i(t_i),\qquad X_iY_j=\mu_{ij}Y_jX_i\quad(i\neq j),
\end{gathered}
\end{equation}
modulo the largest graded ideal that intersects the component of degree zero trivially. The superalgebra $W(2m|n)$, $n$ even, is an example with $\mu_{ij}=(-1)^{|i||j|}$, see \cite[Theorem 3.4]{HarSer2020}. Let
\begin{equation}\label{eq:R}
R=U'(\Fh)\otimes\BF[c_1,\ldots,c_m]\otimes\BF[u_j\mid s_j=-1]/(u_j^2-u_j)
\end{equation}
if $n$ is even, and put $\Lambda(x)=x^{2m}+c_1x^{2m-2}+\cdots+c_m$. If $n$ is odd we adjoin to this ring an element $\theta$ with $\theta^2=\frac{(-1)^m}{2}\Lambda(0)$. For $1\le i\le p$ let $\si_i(h)=h-\nu_i(h)$ for $h\in\Fh$, and
\begin{equation}\label{eq:TGWdatum}
\si_i(c_k)=c_k,\quad \si_i(u_j)=\begin{cases}1-u_i,&j=i,\\u_j,&j\neq i,\end{cases}\quad \si_i(\theta)=s_i\theta,\quad
t_i=\begin{cases}\Lambda(z_i),&\!\!s_i=1,\\u_i\Lambda(z_i),&\!\!s_i=-1,\end{cases}
\end{equation}
and $\mu_{ij}=(-1)^{|i||j|}$. Put $\hat z_k=z_k+|k|$ and, if $s_k=-1$, $\zeta_k=z_k+1-u_k$.

\begin{Corollary}\label{cor:TGWA}
There is an injective homomorphism $Z_W\to\mathcal A_\mu(R,\si,t)$ over $U'(\Fh)$ given by
\begin{align}
\bar v_{-i}&\mapsto\prod_{k>i}(z_i-\hat z_k)^{-s_k}\;Y_i,\qquad \bar v_0\mapsto\prod_{k=1}^p\hat z_k^{-s_k}\prod_{s_k=-1}\zeta_k^{-1}\;\theta,\nonumber\\
\bar v_i&\mapsto q_i\prod_{k<i}(1-z_{-i}-\hat z_k)^{-s_k}\prod_{k\neq i}(\hat z_k-z_{-i})^{-s_k}\prod_{k\neq i,\,s_k=-1}(z_{-i}^2-\zeta_k^2)^{-1}\;X_i,\label{eq:embedding}
\end{align}
where $q_i=(1-2z_{-i})^{-1}$ if $s_i=1$ and $q_i=1$ if $s_i=-1$, multiplied by $1-\frac{1}{2z_{-i}}$ if $n$ is odd. Moreover, $\mathcal A_\mu(R,\si,t)$ is generated by the image of $Z_W$ and the idempotents $u_j$. If $m=0$ or $n\le1$, then the map is an isomorphism. In particular, if $n=0$, then $Z_W$ is a generalized Weyl algebra of rank $m$ over $U'(\Fh)[c_1,\ldots,c_m]$.
\end{Corollary}
\begin{proof}
Let $T_1,\ldots,T_p$ be invertible with $T_ir=\si_i(r)T_i$ and $T_iT_j=\mu_{ij}T_jT_i$. In the skew group ring generated by $R$ and these elements, $X_i=T_i$, or $X_i=(1-u_i)T_i$ if $s_i=-1$, and $Y_i=t_iT_i^{-1}$ satisfy \eqref{eq:TGWA}. Since $\Lambda(z_i)$ is not a zero divisor, a nonzero homogeneous element of the subring they generate stays nonzero when multiplied by a suitable monomial of opposite degree. So this subring is $\mathcal A=\mathcal A_\mu(R,\si,t)$. In particular $R\subset\mathcal A$, the $X_i$ and $Y_j$ supercommute except for $X_i,Y_i$, and if $s_i=-1$ then $X_i^2=Y_i^2=0$ and $u_iX_i=(1-u_i)Y_i=0$. It follows that $\zeta_k$ commutes with all $X_i$ and $Y_i$, $i\neq k$, and also with $X_k$ and $Y_k$.

We check the relations. \eqref{eq:spo2} is clear. In \eqref{eq:spo1} with $a>b$ only the factors that contain both $z_{|a|}$ and $z_{|b|}$ contribute, and we get an identity between linear factors in each case. For example, let $(a,b)=(i,k)$ with $s_i=s_k=1$. The factors are $\frac{1}{(z_i-z_k)(z_i+z_k-1)}$ for $\bar v_i$ and $\frac{1}{z_i+z_k-1}$ for $\bar v_k$. Moving the second one past $X_i$, and the first one past $X_k$, we get
\begin{equation}
\frac{1}{(z_i-z_k)\,e\,(e-1)}=\Bigl(1+\frac{1}{z_i-z_k}\Bigr)\frac{1}{(z_i-z_k+1)\,e\,(e-1)},\qquad e=z_i+z_k-1,
\end{equation}
as required, since $z_{-k}-z_{-i}=z_i-z_k$. The other cases are similar. For \eqref{eq:spo3}, consider
\begin{equation}\label{eq:G}
\prod_{k=1}^p(x^2-\hat z_k^2)^{-s_k}\,G(x)=1-\sum_{j=1}^p\frac{s_jD_j}{z_j^2-x^2}\;\bar v_{-j}\diamond\bar v_j,\qquad G(x)=\Lambda(x)\prod_{s_k=-1}(x^2-\zeta_k^2)^{-1}.
\end{equation}
The left side is a rational function of $x^2$ with value $1$ at infinity and at most simple poles at $x^2=z_j^2$, and one checks that its residue there is the image of $s_jD_j\,\bar v_{-j}\diamond\bar v_j$. So \eqref{eq:G} is a partial fraction expansion. At $x=z_{-i}$ the left side is the image of $-C_i^{-1}\,\bar v_i\diamond\bar v_{-i}$, which gives \eqref{eq:spo3}.

Injectivity: it suffices to consider the component of degree $d\in\mathbb Z^p$. It is spanned over $U'(\Fh)$ by products of the $y_j=\bar v_{-j}\diamond\bar v_j$, a fixed product of generators $\bar v_{\pm i}$ with $d_i\neq0$, and possibly $\bar v_0$, where for $s_j=-1$ the factor $y_j$ occurs at most once, and only if $d_j=0$. By Corollary \ref{cor:ordering} these are linearly independent. In a linear combination of them, let $\{y_j\mid j\in I_0\}$ be a minimal set of factors with $s_j=-1$ that occurs. Put $u_j=1$ for $j\in I_0$ and $u_j=0$ for the other $j$ with $s_j=-1$ and $d_j=0$ (if $d_j\neq0$ then the value of $u_j$ is determined by the factor $\bar v_{\pm j}$). Since $y_j$ is a multiple of $u_j$, only the terms with exactly these factors survive. The images of the $y_i$ with $s_i=1$ are nonzero multiples of the values of $\Lambda$ at $m$ different points, so they are algebraically independent over $U'(\Fh)$. Hence the image is nonzero.

For the same reason $c_1,\ldots,c_m$, and therefore also $\theta$, $X_i$ and $Y_i$, can be expressed in terms of the image and the $u_j$. If $n\le1$ there are no $u_j$. If $n=0$, then moreover $X_i=T_i$ and $Y_i=\Lambda(z_i)T_i^{-1}$, so $\mathcal A$ is a generalized Weyl algebra. If $m=0$, then the homogeneous components of $Z_W$ and $\mathcal A$ have the same finite dimension over $U'(\Fh)$.
\end{proof}

For $n=0$, that is, for $\Fg=\mathfrak{sp}_{2m}$ and the Weyl algebra $W(2m)$, we have $z_{-i}=1-z_i$, and \eqref{eq:embedding} says that
\begin{equation}\label{eq:XY}
X_i=\prod_{k<i}(z_i-z_k)\prod_{k=1}^m(z_i+z_k-1)\;\bar v_i,\qquad Y_i=\prod_{k>i}(z_i-z_k)\;\bar v_{-i}
\end{equation}
commute for different indices and satisfy $Y_iX_i=\Lambda(z_i)$ and $X_iY_i=\Lambda(z_i-1)$, where the coefficients $c_k$ of $\Lambda$ are central in $Z_W$.
This proves the conjecture from \cite{HW2025}, where the case $m=2$ was proved, that $Z_W$ is a \emph{skew-affine} generalized Weyl algebra. Indeed, the elements $t_j=\Lambda(z_j)$, $1\le j\le m$, are affine combinations of $c_1,\ldots,c_m$ with coefficients in $U'(\Fh)$, and conversely, since $z_1^2,\ldots,z_m^2$ are distinct. So the base ring is $U'(\Fh)[t_1,\ldots,t_m]$, and $\si_i(t_j)=t_j$ for $j\neq i$, while $\si_i(t_i)=\Lambda(z_i-1)$ is an affine combination of $t_1,\ldots,t_m$ with coefficients in $U'(\Fh)$.

\section{Diagonal reduction algebras}\label{sec:diagonal}
Let $\Fg$ be finite-dimensional and $B=U(\Fg)$ with the adjoint action. Then $B\rtimes U(\Fg)\cong U(\Fg)\otimes U(\Fg)$ via $t\mapsto t\otimes1$ for $t\in B$ and $x\mapsto x\otimes1+1\otimes x$ for $x\in\Fg$, so $\Fg$ is embedded diagonally. For $z\in\Fg$ we write $z^L=z\otimes1$, and we denote the diagonal copy $z\otimes1+1\otimes z$ of $z$ again by $z$. Let $\{x_i\}$ be a homogeneous basis of $\Fg$ with $[x_i,x_j]=\tensor{f}{_i_j^k}x_k$. By Theorem \ref{thm:presentation}, a complete set of relations for the generators $\overline{x_i^L}$ is
\begin{equation}\label{eq:diagonal}
\bigl(\tensor{S}{_i_j^k^l}-(-1)^{|i||j|}\tensor{S}{_j_i^k^l}\bigr)\,\overline{x_k^L}\diamond\overline{x_l^L}=\tensor{f}{_i_j^k}\,\overline{x_k^L} ,
\end{equation}
where $\tensor{S}{_i_j^k^l}$ is built from the structure constants of $\Fg$ alone. For $\Fgl_n$ see \cite{KhoOgi2010,KhoOgi2011,KhoOgi2017}. For $\mathfrak{osp}(1|2)$ one recovers the presentation in \cite[Theorem 3.5]{HW2022}, except that the coefficient of $\bar x_{-2\al}\diamond\bar x_{2\al}$ in \cite[(3.41i)]{HW2022} and \cite[(2.1h)]{HW2023} should be $1+\frac{2}{(H-2)(H+1)}$.

Now let $\Fg=\mathfrak{osp}(2|2)\cong\Fsl(2|1)$. We take the positive system $\{\al_+,\,\al_-,\,\al_++\al_-\}$, where $\al_\pm$ are odd and isotropic and $\al_++\al_-$ is even. Let $e_\pm\in\Fn_+$ and $f_\pm\in\Fn_-$ be root vectors of weight $\al_\pm$ and $-\al_\pm$, let $e\in\Fn_+$ and $f\in\Fn_-$ be root vectors of weight $\al_++\al_-$ and $-(\al_++\al_-)$, and let $k_\pm=[e_\pm,f_\pm]$. They can be normalized so that the remaining nonzero brackets are
\begin{equation}\label{eq:osp22-brackets}
\begin{gathered}
{}[e_+,e_-]=2e,\qquad [f_+,f_-]=2f,\qquad [e,f]=k_++k_-,\\
[e_\pm,f]=2f_\mp,\qquad [e,f_\pm]=2e_\mp,\\
[e_\pm,k_\mp]=4e_\pm,\qquad [k_\mp,f_\pm]=4f_\pm,\qquad [e,k_\pm]=4e,\qquad [k_\pm,f]=4f.
\end{gathered}
\end{equation}
The quadratic Casimir is
\begin{equation}\label{eq:osp22-casimir}
\Om=\Om_0+fe+f_+e_++f_-e_-,\qquad \Om_0=-\tfrac14k_+k_-.
\end{equation}

The automorphism $\si$ interchanging the subscripts $+$ and $-$, and the anti-automorphism $\tau$ interchanging $e\leftrightarrow f$, $e_\pm\leftrightarrow f_\pm$ and fixing $k_\pm$, which reverses products without signs, both preserve $\Om$ and hence $P$. So they induce an automorphism and an anti-automorphism of the diagonal reduction algebra.

\begin{figure}[h]
\begin{tikzpicture}[scale=1.15,>={Stealth[length=5pt]},every node/.style={inner sep=2.5pt},lab/.style={font=\scriptsize,inner sep=1pt}]
\node (L) at (-2,0) {$f$};
\node (BL) at (-1,-1) {$f_+$};
\node (TL) at (-1,1) {$f_-$};
\node (C) at (0,0) {$k_+,k_-$};
\node (TR) at (1,1) {$e_+$};
\node (BR) at (1,-1) {$e_-$};
\node (R) at (2,0) {$e$};
\draw[->] (L) -- (TL); \draw[->] (L) -- (BL); \draw[->] (L) -- (C);
\draw[->] (TL) -- (TR); \draw[->] (BL) -- (BR);
\draw[->] (BL) -- (C); \draw[->] (TL) -- (C);
\draw[->] (C) -- (TR); \draw[->] (C) -- (BR); \draw[->] (C) -- (R);
\draw[->] (TR) -- (R); \draw[->] (BR) -- (R);
\begin{scope}[xshift=4cm]
\draw[->] (0,0) -- (.8,.8) node[right] {$\al_+$};
\draw[->] (0,0) -- (1.6,0) node[right] {$\al_++\al_-$};
\draw[->] (0,0) -- (.8,-.8) node[right] {$\al_-$};
\end{scope}
\end{tikzpicture}
\caption{The adjoint representation of $\mathfrak{osp}(2|2)$ and its positive root steps.}\label{fig:osp22}
\end{figure}
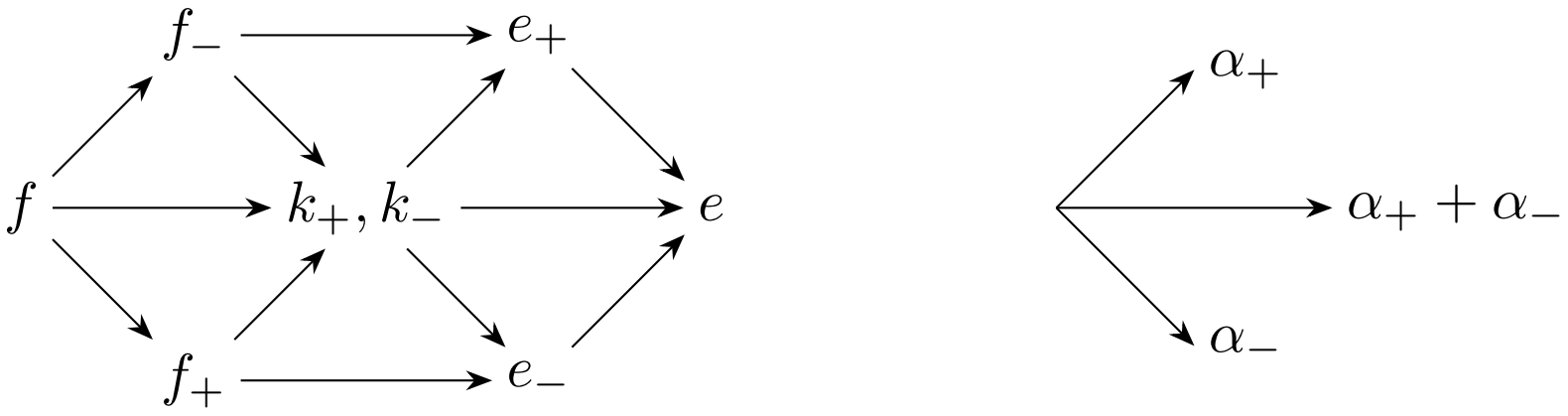

We have $k_+^{-\la}=k_++4n$ and $k_-^{-\la}=k_-+4m$ for $\la=m\al_++n\al_-$, so by \eqref{eq:osp22-casimir}
\begin{equation}\label{eq:phi-mn}
\varphi_{mn}:=\varphi_{m\al_++n\al_-}=\frac{1}{mk_++nk_-+4mn}.
\end{equation}
We write $\varphi_+=\varphi_{10}=1/k_+$ and $\varphi_-=\varphi_{01}=1/k_-$.

\begin{Lemma}\label{lem:phi}
$\varphi_{11}+\varphi_++4\varphi_{11}\varphi_+=\dfrac{\varphi_{11}\varphi_+}{\varphi_{21}}$ and $\varphi_{11}+\varphi_-+4\varphi_{11}\varphi_-=\dfrac{\varphi_{11}\varphi_-}{\varphi_{12}}$.
\end{Lemma}
\begin{proof}
Divide the first identity by $\varphi_{11}\varphi_+$. It becomes $k_++(k_++k_-+4)+4=2k_++k_-+8$. The second is its image under $\si$.
\end{proof}

We write
\begin{equation}
E=\overline{e^L},\quad E_\pm=\overline{e_\pm^L},\quad K_\pm=\overline{k_\pm^L},\quad F_\pm=\overline{f_\pm^L},\quad F=\overline{f^L},\qquad K=K_++K_-,
\end{equation}
so capital letters are generators of the diagonal reduction algebra, while $k_\pm\in\Fh$ are dynamical scalars.

We think of the inverse formula \eqref{eq:inverse-bracket} in terms of paths in Figure \ref{fig:osp22}. In $\overline{z^Lw^L}$ the right factor climbs a path starting from $w$, while the left factor descends from $z$ by the same steps. The coefficient \eqref{eq:F-tails} has one factor $\varphi_\la$ for each vertex except the last, where $\la$ is what remains to be climbed. The iterated brackets in the right factors are listed in Table \ref{tab:osp22}, and those in the left factors are obtained from them by applying $\tau$.

\begin{table}[h]
\renewcommand{\arraystretch}{1.25}
\begin{tabular}{l|l}
start $w$ & end of path, by steps ($+$ is $\al_+$, $-$ is $\al_-$, $\ast$ is $\al_++\al_-$)\\ \hline
$e_\pm$ & $(\mp)\;2e$\\
$k_\pm$ & $(\mp)\;4e_\mp$,\quad $(\ast)\;4e$,\quad $(\mp\pm)\;8e$\\
$f_\pm$ & $(\pm)\;k_\pm$,\quad $(\ast)\;2e_\mp$,\quad $(\pm\mp)\;4e_\mp$,\quad $(\pm\ast)\;4e$,\quad $(\ast\pm)\;4e$,\quad $(\pm\mp\pm)\;8e$\\
$f$ & $(\pm)\;2f_\mp$,\quad $(\ast)\;k_++k_-$,\quad $(\pm\mp)\;2k_\mp$,\quad $(\pm\ast)\;4e_\pm$,\quad $(\ast\pm)\;4e_\pm$,\quad $(\pm\mp\pm)\;8e_\pm$,\\
& $(\ast\ast)\;8e$,\quad $(\ast\pm\mp)\;8e$,\quad $(\pm\mp\ast)\;8e$,\quad $(\pm\ast\mp)\;8e$,\quad $(\pm\mp\pm\mp)\;16e$
\end{tabular}
\medskip
\caption{Iterated brackets $[e_{\be_\ell},\cdots,[e_{\be_1},w]\cdots]$.}\label{tab:osp22}
\end{table}

For example,
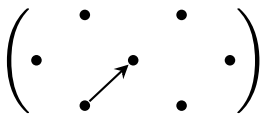
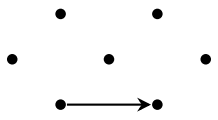
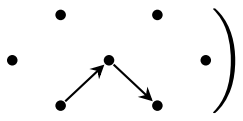
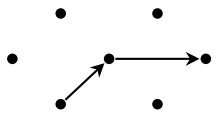
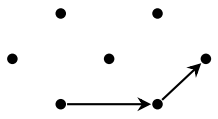
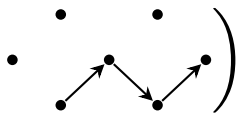
\begin{align}
\overline{e_+^Lf_+^L}&=E_+\diamond F_++K_+\Big(\ap{BL,C}\Big)\diamond K_++F_-\Big(4\,\ap{BL,BR}+16\,\ap{BL,C,BR}\Big)\diamond E_- \nonumber\\[4pt]
&\quad+F\Big(16\,\ap{BL,C,R}+16\,\ap{BL,BR,R}+64\,\ap{BL,C,BR,R}\Big)\diamond E \nonumber\\[4pt]
&=E_+\diamond F_++K_+\varphi_+\diamond K_++4F_-\varphi_{11}(1+4\varphi_-)\diamond E_- \nonumber\\
&\quad+16F\varphi_{21}\big(\varphi_{11}+\varphi_++4\varphi_{11}\varphi_+\big)\diamond E \nonumber\\
&=E_+\diamond F_++K_+\varphi_+\diamond K_++4F_-\varphi_{11}(1+4\varphi_-)\diamond E_-+16F\varphi_{11}\varphi_+\diamond E,\label{eq:EpFp}
\end{align}
where each picture stands for the coefficient of the path, and the last step is Lemma \ref{lem:phi}. In the same way, using Lemma \ref{lem:phi} to combine the coefficients of the longest paths, we get
\begin{align}
\overline{e^Lf_+^L}&=E\diamond F_++2E_-\varphi_+\diamond K_++2(K+4K_-\varphi_-)\varphi_{11}\diamond E_-+16F_+\varphi_{11}\varphi_+\diamond E,\label{eq:EFp}\\
\overline{e^Lf^L}&=E\diamond F+4E_-\varphi_+\diamond F_-+4E_+\varphi_-\diamond F_+ \nonumber\\
&\quad+K\varphi_{11}\diamond K+4K_+\varphi_{11}\varphi_+\diamond K_++4K_-\varphi_{11}\varphi_-\diamond K_- \nonumber\\
&\quad+16F_+\varphi_{11}\varphi_+\diamond E_++16F_-\varphi_{11}\varphi_-\diamond E_- \nonumber\\
&\quad+64F\varphi_{22}\varphi_{11}(1+2\varphi_++2\varphi_-)\diamond E.\label{eq:EF}
\end{align}
Up to $\si$ and $\tau$, the other products with at least one correction term are
\begin{align}
\overline{e_+^Lf_-^L}&=E_+\diamond F_-+4F_-\varphi_{11}\diamond E_+, &
\overline{f_+^Le_+^L}&=F_+\diamond E_++4F\varphi_-\diamond E, \nonumber\\
\overline{e_+^Le_-^L}&=E_+\diamond E_-+2K_+\varphi_+\diamond E, &
\overline{e^Le_+^L}&=E\diamond E_++4E_+\varphi_-\diamond E, \nonumber\\
\overline{e_+^Lk_+^L}&=E_+\diamond K_++8F_-\varphi_{11}\diamond E, &
\overline{k_+^Le_+^L}&=K_+\diamond E_++8F_-\varphi_-\diamond E, \nonumber\\
\overline{k_+^Lk_-^L}&=K_+\diamond K_-+16F\varphi_{11}\diamond E, &&\label{eq:short}
\end{align}
together with
\begin{align}
\overline{e_+^Lk_-^L}&=E_+\diamond K_-+4K_+\varphi_+\diamond E_++8F_-\varphi_{11}(1+4\varphi_-)\diamond E, \nonumber\\
\overline{e^Lk_+^L}&=E\diamond K_++8E_+\varphi_-\diamond E_-+4(K+4K_+\varphi_+)\varphi_{11}\diamond E, \nonumber\\
\overline{k_+^Lk_+^L}&=K_+\diamond K_++16F_-\varphi_-\diamond E_-+16F\varphi_{11}(1+4\varphi_+)\diamond E.\label{eq:medium}
\end{align}

Substituting these into $\overline{z^Lw^L}-(-1)^{|z||w|}\,\overline{w^Lz^L}=\overline{[z,w]^L}$ we get the relations.

\begin{Theorem}\label{thm:osp22}
In the diagonal reduction algebra of $\mathfrak{osp}(2|2)$, the generators $E$, $E_\pm$, $K_\pm$, $F_\pm$, $F$ satisfy the following relations, where upper signs or lower signs are taken throughout. Among the odd generators:
\begin{align}
E_\pm\diamond E_\pm&=0,\qquad F_\pm\diamond F_\pm=0,\\
E_+\diamond E_-+E_-\diamond E_+&=2E-2(K_+\varphi_++K_-\varphi_-)\diamond E,\\
F_+\diamond F_-+F_-\diamond F_+&=2F-2F\diamond(\varphi_+K_++\varphi_-K_-),\\
E_\pm\diamond F_\mp+F_\mp\diamond E_\pm&=-4F_\mp\varphi_{11}\diamond E_\pm,\\
E_\pm\diamond F_\pm+F_\pm\diamond E_\pm&=K_\pm-K_\pm\varphi_\pm\diamond K_\pm-4F_\mp\varphi_{11}(1+4\varphi_\mp)\diamond E_\mp \nonumber\\
&\quad-4F(\varphi_\mp+4\varphi_{11}\varphi_\pm)\diamond E.
\end{align}
Between Cartan and odd generators:
\begin{align}
E_\pm\diamond K_\pm-K_\pm\diamond E_\pm&=-8F_\mp(\varphi_{11}-\varphi_\mp)\diamond E,\\
E_\pm\diamond K_\mp-K_\mp\diamond E_\pm&=4E_\pm-4K_\pm\varphi_\pm\diamond E_\pm-8F_\mp\varphi_{11}(1+4\varphi_\mp)\diamond E,\\
K_\pm\diamond F_\pm-F_\pm\diamond K_\pm&=-8F(\varphi_{11}-\varphi_\mp)\diamond E_\mp,\\
K_\mp\diamond F_\pm-F_\pm\diamond K_\mp&=4F_\pm-4F_\pm\varphi_\pm\diamond K_\pm-8F\varphi_{11}(1+4\varphi_\mp)\diamond E_\mp.
\end{align}
Between even root generators and odd generators:
\begin{align}
E\diamond E_\pm-E_\pm\diamond E&=-4E_\pm\varphi_\mp\diamond E,\\
F_\pm\diamond F-F\diamond F_\pm&=-4F\varphi_\mp\diamond F_\pm,\\
E\diamond F_\pm-F_\pm\diamond E&=2E_\mp-2E_\mp\varphi_\pm\diamond K_\pm-2(K+4K_\mp\varphi_\mp)\varphi_{11}\diamond E_\mp \nonumber\\
&\quad-16F_\pm\varphi_{11}\varphi_\pm\diamond E,\\
E_\pm\diamond F-F\diamond E_\pm&=2F_\mp-2K_\pm\varphi_\pm\diamond F_\mp-2F_\mp\varphi_{11}\diamond(K+4\varphi_\mp K_\mp) \nonumber\\
&\quad-16F\varphi_{11}\varphi_\pm\diamond E_\pm.
\end{align}
Among the even generators:
\begin{align}
K_+\diamond K_-&=K_-\diamond K_+,\\
E\diamond K_\pm-K_\pm\diamond E&=4E-8E_\pm\varphi_\mp\diamond E_\mp-4(K+4K_\pm\varphi_\pm)\varphi_{11}\diamond E,\\
K_\pm\diamond F-F\diamond K_\pm&=4F-8F_\mp\varphi_\mp\diamond F_\pm-4F\varphi_{11}\diamond(K+4\varphi_\pm K_\pm),\\
E\diamond F-F\diamond E&=K-4E_-\varphi_+\diamond F_--4E_+\varphi_-\diamond F_+ \nonumber\\
&\quad-K\varphi_{11}\diamond K-4K_+\varphi_{11}\varphi_+\diamond K_+-4K_-\varphi_{11}\varphi_-\diamond K_- \nonumber\\
&\quad-16F_+\varphi_{11}\varphi_+\diamond E_+-16F_-\varphi_{11}\varphi_-\diamond E_- \nonumber\\
&\quad-64F\varphi_{22}\varphi_{11}(1+2\varphi_++2\varphi_-)\diamond E.
\end{align}
Together with the weight relations, these $32$ relations are a complete presentation over $U'(\Fh)$.
\end{Theorem}
\begin{proof}
This is Theorem \ref{thm:presentation} with the products \eqref{eq:EpFp}--\eqref{eq:medium} and their images under $\si$ and $\tau$.
\end{proof}

\end{document}